\documentclass[12pt,a4paper]{amsart}
\usepackage{amsmath, amssymb, amsthm, mathtools}
\usepackage{enumerate}
\usepackage[colorlinks=false,
            linkbordercolor={0 0 1},
            citebordercolor={0 1 0},
            urlbordercolor={1 0 0}
]{hyperref}
\numberwithin{equation}{section}
\newtheorem{theorem}{Theorem}[section]
\newtheorem{lemma}[theorem]{Lemma}
\newtheorem{corollary}[theorem]{Corollary}
\newtheorem{proposition}[theorem]{Proposition}
\newtheoremstyle{remarkstyle}
   {}
   {}
  {\normalfont}
  {}
  {\itshape}
  {.}
  { }
  {}
\theoremstyle{remarkstyle}
\newtheorem*{remark}{Remark}
\allowdisplaybreaks[4]
\newcommand{\crd}{\operatorname{crd}}
\def\Xint#1{\mathchoice
  {\XXint\displaystyle\textstyle{#1}}%
  {\XXint\textstyle\scriptstyle{#1}}%
  {\XXint\scriptstyle\scriptscriptstyle{#1}}%
  {\XXint\scriptscriptstyle\scriptscriptstyle{#1}}%
  \!\int}
\def\XXint#1#2#3{{\setbox0=\hbox{$#1{#2#3}{\int}$}
  \vcenter{\hbox{$#2#3$}}\kern-.5\wd0}}
\def\fint{\Xint-}

\begin{document}

\author[K. Matsuzaki]{Katsuhiko Matsuzaki \textsuperscript{$a$}}
\address{$a.$ Department of Mathematics, School of Education, Waseda University, Tokyo 169-8050, Japan}
\email{matsuzak@waseda.jp}

\author[F. Tao]{Fei Tao \textsuperscript{$b$}}
\address{$b.$ Beijing International Center for Mathematical Research, Peking University, Beijing 100871, P. R. China}
\email{ferrytau@pku.edu.cn}

\thanks{The first author is partially supported by Japan Society for the Promotion of Science (KAKENHI 23K25775 and 23K17656); the second author is partially supported by National Key R \& D Program of China (2025YFA1017500)}


\title[Dyadic Turning Angles]{Dyadic Turning Angles and \texorpdfstring{$p$}{p}-Weil--Petersson Curves}

\begin{abstract}
Let $\Gamma\subset\mathbb C$ be a rectifiable Jordan curve.
Let $\Gamma_n$ be the inscribed polygon of $\Gamma$ with vertices $z_j^n$ that partition $\Gamma$ into $2^n$ arcs of equal length.
The turning angles of $\Gamma_n$ at $z_j^n$ are denoted by $\theta(n,j)$.
We show that for any choice of base point, and for any $1<p<\infty$, the sum $\sum_{n,j}\theta(n,j)^p$ is comparable to the $p$-th power of the $B^{1/p}_{p,p}$ seminorm of the unit tangent of $\Gamma$.
The comparison constants depend only on $p$.
As a consequence, we obtain that $\Gamma$ is a $p$-Weil--Petersson curve if and only if this sum is finite for some base point.
When $p=2$, we answer a question of Bishop without the chord-arc assumption on $\Gamma$.
We also give some conditions on the unit tangent to belong to $B^s_{p,q}$ and some conditions using excess length.
For curves of length $1$ with unit tangent in $W^{1,p}(\mathbb T)$, we show that the limit of the rescaled angle sums is the integral of the $p$-th power of the curvature.
We show that the angle sum is minimized only for circles.
\end{abstract}

\maketitle

\section{Introduction}\label{sec:intro}
Bishop \cite[Theorem~1.1]{BishopAnnals} showed that a chord-arc curve $\Gamma\subset\mathbb C$ is a Weil--Petersson quasicircle (the definition is recalled below) if and only if its arclength parametrization is in $H^{3/2}(\mathbb T)$, or equivalently, if its unit tangent is in $H^{1/2}(\mathbb T)$.
Other equivalent analytic conditions can be found in \cite{BishopRMI}.
His geometric characterizations make use of inscribed polygons $\Gamma_n$ with vertices $z^n_j$ dividing $\Gamma$ into $2^n$ arcs of equal length.
Let $\theta(n,j)$ denote the angle between the adjacent oriented sides $[z^n_{j-1},z^n_j]$ and $[z^n_j,z^n_{j+1}]$.
Among the questions asked in \cite{BishopAnnals} (Section~23, pp.~173--174), Bishop states that his Theorems~1.3 and~1.5 imply that $\sum_{n\ge1}\sum_j\theta(n,j)^2<\infty$ for all Weil--Petersson curves, independent of the choice of base point $z_0$.
He then asks if the converse is true, and if so, whether the chord-arc condition, or some other similar condition, is required.

We show that the converse is true, assuming only that $\Gamma$ is a rectifiable Jordan curve, for one fixed base point.
In fact, for any rectifiable Jordan curve $\Gamma\subset\mathbb C$ of length $1$ and for any $1<p<\infty$, we prove that
\begin{equation}\label{eq:intro-main}
\sum_{n\ge1}\sum_{j=0}^{2^n-1}\theta(n,j)^p
\;\asymp\;
\int_{\mathbb T}\int_{\mathbb T}\frac{|\tau(s)-\tau(t)|^p}{|s-t|^2}\,ds\,dt,
\end{equation}
where $\tau$ is the unit tangent to $\Gamma$ parametrized by arclength. The comparison constants depend on $p$ only (Theorem~\ref{thm:main}).
The right-hand side of \eqref{eq:intro-main} is the $p$-th power of the seminorm of $\tau$ in the critical homogeneous Besov space $B^{1/p}_{p,p}(\mathbb T)$. When $p=2$, this space is $H^{1/2}(\mathbb T)$.
If the angle sum is finite for some base point, then $\Gamma$ is chord-arc and asymptotically smooth, and the angle sums are bounded uniformly for all base points.
On the other hand, there exist families of smooth curves with uniformly bounded angle sums whose chord-arc constants are unbounded (Proposition~\ref{prop:pinching}).

We combine \eqref{eq:intro-main} with the analytic characterization of integrable Teichm\"uller spaces.
Let $1<p<\infty$.
A bounded Jordan curve $\Gamma\subset\mathbb C$ is called a \emph{$p$-Weil--Petersson curve} \cite{Guo,Tang,WeiMatsuzakiJGA} if any conformal map $f$ of the unit disk $\mathbb D$ onto the bounded domain bounded by $\Gamma$ can be extended to a quasiconformal map of the Riemann sphere $\widehat{\mathbb C}$ with complex dilatation which is $p$-integrable on $\mathbb D^*=\widehat{\mathbb C}\setminus\overline{\mathbb D}$ with respect to the hyperbolic area measure.
For $p=2$, this is the definition of a Weil--Petersson curve.
We show that a curve $\Gamma$ is $p$-Weil--Petersson if and only if it is rectifiable and satisfies $\sum_{n\ge1}\sum_j\theta(n,j)^p<\infty$ for a choice of base point (Theorem~\ref{thm:pwp}).
For $p=2$, this solves Bishop's question.
The analytic characterization we use is given in \cite{WeiMatsuzakiJGA,MatsuzakiWeiArkiv}.
Some of these results are stated in Section~\ref{sec:analytic-prelim}.
For other characterizations of $p$-integrable quasicircles, see Liu and Shen \cite{LiuShen}.
Mesikepp \cite[Theorem~9.1]{Mesikepp} shows a $\beta^p$-criterion for quasicircles when $p\ge2$.
This result and his Theorems~9.3 and~9.10, along with those in \cite{MatsuzakiWeiArkiv}, show this for $1<p<2$ as well.

We extend Theorem~\ref{thm:main} to Besov spaces $B^s_{p,q}(\mathbb T)$ with $1\le p\le\infty$, $0<s<1$, and $0<q\le\infty$.
In Theorem~\ref{thm:besov} we show that $\tau\in B^s_{p,q}(\mathbb T)$ is equivalent to a weighted $\ell^q$ condition on the turning angles of the curves.
Similarly, in Corollary~\ref{cor:holder} we give a characterization of curves in $C^{1,s}$ for $0<s\le1$.
For $1<p<\infty$, the comparison in \eqref{eq:intro-main} is also valid for polygons obtained by quasisymmetric reparametrizations of the dyadic partition (Theorem~\ref{thm:qs-sampling}).
If $\Gamma$ is chord-arc, then the vertices of the partition can be chosen to be points of equal harmonic measure on $\Gamma$ (Corollary~\ref{cor:harmonic}).

We give a criterion involving excess length with respect to a base point.
We write $\ell(\sigma)$ for the length of a rectifiable curve $\sigma$.
Bishop's polygonal characterization \cite[Theorem~1.3]{BishopAnnals} relies on a bound on the sum $\sum_{n\ge1}2^n(\ell(\Gamma)-\ell(\Gamma_n))$ uniform with respect to the base points.
If we choose a corner of a square as base point, then the sum is finite.
Thus, to detect corners, one base point is not sufficient.
This problem can be overcome if we replace each dyadic arc by the union of two consecutive dyadic arcs.

Let $\Delta(\sigma)\coloneqq\ell(\sigma)-\crd(\sigma)$ be the \emph{excess length} of the arc $\sigma$, where $\crd(\sigma)$ is the length of the chord connecting the endpoints of $\sigma$.
Let $\Gamma_j^n$ be the arc between $z_j^n$ and $z_{j+1}^n$.
For $1<p<\infty$ and $\ell(\Gamma)=1$, we have
\[
\sum_{n\ge1}\sum_j\bigl(2^n\Delta(\Gamma^n_j\cup\Gamma^n_{j+1})\bigr)^{p/2}\;\asymp\;\sum_{n\ge1}\sum_j\theta(n,j)^p,
\]
where the constants depend only on $p$ (Theorem~\ref{thm:excess}).
For the square with a vertex as the base point, the perimeter sum is finite, but the sum over the unions of two consecutive arcs is infinite.
As an application of Theorem~\ref{thm:excess}, we generalize Bishop's perimeter criterion to $1<p<\infty$, and show that the uniform bound with respect to all base points can be replaced by the finiteness for two base points separated by one third of the arclength (Corollary~\ref{cor:general-p}).

We examine the angle sums in one generation.
For $1<p<\infty$ and $\ell(\Gamma)=1$, if $\tau\in W^{1,p}(\mathbb T)$, then
\[
\lim_{n\to\infty}2^{n(p-1)}\sum_j\theta(n,j)^p=\int_{\mathbb T}|\tau'(s)|^p\,ds,
\]
uniformly with respect to the choice of the base point.
On the other hand, if there is a base point such that
\[
\liminf_{n\to\infty}2^{n(p-1)}\sum_j\theta(n,j)^p<\infty,
\]
then $\tau\in W^{1,p}(\mathbb T)$ (Theorem~\ref{thm:curvature}).
Here, we use the homogeneous seminorm of the Sobolev space $W^{1,p}(\mathbb T)$ given by $\|\tau \|_{W^{1,p}}=\|\tau'\|_{L^p}$.
Mucci and Saracco \cite{MucciSaracco} have studied the relation between discrete curvature energies of inscribed polygons and the $p$-elastic energy of a curve.
Theorem~\ref{thm:curvature} gives a similar result for dyadic partitions with respect to arclength.
By Fenchel's theorem for polygons and H\"older's inequality, it follows that
\[
\sum_j\theta(n,j)^p\ge(2\pi)^p\,2^{-n(p-1)}
\qquad(n\ge1).
\]
Equality holds for all $n$ if and only if $\Gamma$ is a circle (Theorem~\ref{thm:rigidity}).
By Fenchel's theorem, we have $\sum_{n\ge1}\sum_j\theta(n,j)^p=\infty$ for any rectifiable Jordan curve and any $0<p\le1$ (Proposition~\ref{prop:endpoint}).

\medskip

This paper is structured as follows.
In Section~\ref{sec:prelim}, we introduce notation and recall the definition of Besov spaces on $\mathbb T$.
Theorem~\ref{thm:main} and its extensions are proved in Section~\ref{sec:angles}.
The characterization of $p$-Weil--Petersson curves via turning angles is proved in Section~\ref{sec:pwp}.
In Section~\ref{sec:excess}, we relate the angle sums to excess length and curvature of curves. We show that angle sums are minimized only on circles.

\section{Preliminaries}\label{sec:prelim}

\subsection{Inscribed dyadic polygons}
Let the real inner product be $\langle z,w\rangle=\operatorname{Re}(z\overline w)$.
We identify the unit circle $\mathbb T=\partial\mathbb D$ with $\mathbb R/\mathbb Z$ via $t\mapsto e^{2\pi it}$.
We consider the Lebesgue measure on $\mathbb R/\mathbb Z$ of total mass $1$.
Let $s,t\in\mathbb T$ and define the distance between them as $|s-t|\coloneqq\min_{k\in\mathbb Z}|s-t-k|$. Also define the length of an interval $I\subset\mathbb T$ as $|I|$.
Let $\Gamma\subset\mathbb C$ be a rectifiable Jordan curve.
Since the turning angles of $\Gamma$ are invariant under similarity transformations, we may normalize $\ell(\Gamma)=1$.
Let $z_0\in\Gamma$ and take the arclength parameterization $\gamma\colon\mathbb T\to\Gamma$ with $\gamma(0)=z_0$.
The map $\gamma$ is injective and 1-Lipschitz.
Let $\tau\coloneqq\gamma'$ be the unit tangent vector to $\gamma$.
Then $|\tau|=1$ almost everywhere.
Let $I=[s,t]\subset\mathbb T$ be an interval of positive length.
For an integrable function $g$ on $I$, we write
\[
g_I\coloneqq\fint_Ig(u)\,du\coloneqq\frac1{|I|}\int_Ig(u)\,du.
\]
In particular, $\tau_I$ is the mean of $\tau$ over $I$.
Therefore, $|I|\tau_I=\gamma(t)-\gamma(s)$.
This vector is not equal to zero if $I$ is a proper subinterval of $\mathbb T$.
For $I=\mathbb T$, the same definition of the mean gives $\tau_{\mathbb T}=0$.
For a proper interval $I$, let $u_I\coloneqq\tau_I/|\tau_I|$ be the direction of the chord of $\gamma(I)$.

For an integer $n\ge1$ and $j\in\mathbb Z$, with $j$ taken modulo $2^n$, set
\[
I^n_j\coloneqq\bigl[j2^{-n},(j+1)2^{-n}\bigr],\qquad
z^n_j\coloneqq\gamma(j2^{-n}),\qquad
\Gamma^n_j\coloneqq\gamma(I^n_j).
\]
$\Gamma$ is divided into $2^n$ arcs $\Gamma^n_j$ of length $2^{-n}$ by the vertices $z^n_0=z_0,z^n_1,\dots,z^n_{2^n-1}$.
The closed polygonal path with these vertices, traversed in cyclic order, is denoted by $\Gamma_n$, and the sum of its side lengths is denoted by $\ell(\Gamma_n)$.
Following \cite{BishopAnnals}, we call the arcs $\Gamma^n_j$ dyadic subarcs of generation $n$.
The children of the interval $I^n_j$ are the intervals $I^{n+1}_{2j}$ and $I^{n+1}_{2j+1}$.
More generally, the dyadic intervals contained in $I^n_j$ are its descendants.

The sides of $\Gamma_n$ have the directions
\[
u^n_j\coloneqq\frac{z^n_{j+1}-z^n_j}{|z^n_{j+1}-z^n_j|}=\frac{\tau_{I^n_j}}{|\tau_{I^n_j}|},
\]
and its turning angle at $z^n_j$ is
\begin{equation}\label{eq:arcsin}
\theta(n,j)\coloneqq\arccos\langle u^n_{j-1},u^n_j\rangle=
2\arcsin\frac{|u_j^n-u_{j-1}^n|}{2}
\in[0,\pi],
\end{equation}
which implies
\begin{equation}\label{eq:angle}
|u_j^n-u_{j-1}^n|
\le \theta(n,j)
\le \frac{\pi}{2}|u_j^n-u_{j-1}^n|.
\end{equation}
The angle $\theta(n,0)$ between the last and the first side is included.
If $n=1$, the polygon $\Gamma_1$ is a line segment and the angle at both endpoints is $\pi$.

For $p>0$ and an integer $N\ge1$ we set
\[
\Theta_p(\Gamma,z_0;N)\coloneqq\sum_{n\ge N}\sum_{j=0}^{2^n-1}\theta(n,j)^p,
\qquad
\Theta_p(\Gamma,z_0)\coloneqq\Theta_p(\Gamma,z_0;1).
\]
Reversing the orientation of $\gamma$ does not change these sums.

The length, chord length and diameter of an arc $\sigma\subset\Gamma$ are denoted by $\ell(\sigma)$, $\crd(\sigma)$ and ${\rm diam}(\sigma)$, respectively.
Bishop \cite[Section~4]{BishopAnnals} calls $\Delta(\sigma)\coloneqq\ell(\sigma)-\crd(\sigma)$ the \emph{excess length} of $\sigma$.
For the closed curve itself we set $\crd(\Gamma)=0$ and $\Delta(\Gamma)=\ell(\Gamma)$.
If there is a constant $C\ge1$ such that $\ell(\sigma)\le C\crd(\sigma)$ for all subarcs $\sigma$ of $\Gamma$, where $\sigma$ is the shorter arc between its endpoints, then $\Gamma$ is called \emph{chord-arc}. Further, $\Gamma$ is \emph{asymptotically smooth} if $\ell(\sigma)/\crd(\sigma)\to1$ as $\crd(\sigma)\to0$ for such shorter arcs $\sigma$.
Furthermore, $\Gamma$ is of \emph{bounded turning} if there exists a constant $C\ge 1$ such that for any two points $z,w\in \Gamma$ there is a subarc $\sigma\subset\Gamma$ connecting them with $\operatorname{diam}(\sigma)\le C|z-w|$.
This is equivalent to saying that $\Gamma$ is a quasicircle.

\subsection{Besov spaces}
For a measurable function $f\colon\mathbb T\to\mathbb C$, $1<p<\infty$, and $0<r\le1/2$, let
\[
\mathcal S_p(f;r)\coloneqq\iint_{\{|s-t|\le r\}}\frac{|f(s)-f(t)|^p}{|s-t|^2}\,ds\,dt.
\]
When $r>1/2$, let $\mathcal S_p(f;r)\coloneqq\mathcal S_p(f;1/2)$.
Then $\|f\|_{B_p}\coloneqq\mathcal S_p(f;1/2)^{1/p}$ is the Gagliardo seminorm of the critical homogeneous Besov space
\[
B_p(\mathbb T)\coloneqq B^{1/p}_{p,p}(\mathbb T).
\]
In particular, $B_2(\mathbb T)=H^{1/2}(\mathbb T)$.
Then $\gamma\in B^{1+1/p}_{p,p}(\mathbb T)$ holds if and only if $\tau\in B_p(\mathbb T)$. For $p=2$, the condition on $\gamma$ is $\gamma\in H^{3/2}(\mathbb T)$.
Let $t=s+\rho$.
Then
\begin{equation}\label{eq:translation}
\mathcal S_p(f;r)=2\int_0^{r}\|f(\cdot+\rho)-f\|_{L^p(\mathbb T)}^p\,\frac{d\rho}{\rho^2}\qquad(0<r\le1/2).
\end{equation}
In the following, $C_p$ denotes a positive constant which depends on $p$ only and can change from line to line.

\section{Turning Angles and the Regularity of the Tangent}\label{sec:angles}

In this section $\Gamma\subset\mathbb C$ is a rectifiable Jordan curve of length $1$.
We prove the comparison \eqref{eq:intro-main}.
We then extend these results to the homogeneous Besov spaces $B^s_{p,q}(\mathbb T)$ with $0<s<1$ and to quasisymmetric reparametrizations of the dyadic partition.

\subsection{Auxiliary lemmas}
The following two lemmas deal with directions of averages.

\begin{lemma}\label{lem:cone}
Let $x,y\in\mathbb C$ be two complex numbers with unit modulus.
Let $\theta$ be the angle between them.
Let $b,c>0$ with $bx+cy\ne0$, and let $w=(bx+cy)/|bx+cy|$.
Then the angle between $w$ and $x$ and the angle between $w$ and $y$ are both at most $\theta$.
In particular, $|w-x|\le\theta$ and $|w-y|\le\theta$.
\end{lemma}

\begin{proof}
If $\theta<\pi$ then $w$ is on the shorter arc connecting $x$ and $y$ on the unit circle.
The lengths of both subarcs, the one from $w$ to $x$ and the one from $w$ to $y$, are at most $\theta$, and the Euclidean distance between the endpoints of each subarc is at most its length.
If $\theta = \pi$ then $y = -x$, and since $b \neq c$ it follows that $w = \pm x$.
Then both of the angles are $0$ or $\pi$ and the distances are at most $2 < \pi$.
\end{proof}

\begin{lemma}\label{lem:averages}
Let $(X,\mu)$ and $(Y,\nu)$ be probability spaces, and let $\xi\colon X\to\mathbb C$ and $\eta\colon Y\to\mathbb C$ be measurable, such that $|\xi|=|\eta|=1$ almost everywhere.
Assume that $v=\int_X\xi\,d\mu$ and $w=\int_Y\eta\,d\nu$ are nonzero.
Let $\theta\in[0,\pi]$ be the angle between them.
For $1\le p<\infty$,
\[
\theta^p\le(2\pi)^p\int_X\int_Y|\xi(x)-\eta(y)|^p\,d\nu(y)\,d\mu(x).
\]
In particular,
\[
\theta\le2\pi\operatorname*{ess\,sup}_{(x,y)\in X\times Y}|\xi(x)-\eta(y)|.
\]
\end{lemma}

\begin{proof}
Let $R$ denote the double integral on the right hand side.
From Jensen's inequality we get $|v-w|\le R^{1/p}$.
For almost every $y\in Y$, using Jensen's inequality and $|\eta(y)|=1$, we get
\[
\int_X|\xi(x)-\eta(y)|^p\,d\mu(x)\ge|v-\eta(y)|^p\ge(1-|v|)^p.
\]
Hence $1-|v|\le R^{1/p}$, and similarly $1-|w|\le R^{1/p}$.
From \eqref{eq:angle} and the triangle inequality, we obtain
\[
\theta\le\frac{\pi}{2}\Bigl|\frac{v}{|v|}-\frac{w}{|w|}\Bigr|\le\frac{\pi}{2}\bigl((1-|v|)+|v-w|+(1-|w|)\bigr)\le\frac{3\pi}{2}R^{1/p}.
\]
The final inequality in the lemma is obtained since $R$ is at most the $p$-th power of the essential supremum.
\end{proof}

We introduce some notation and properties.
For $g \in L^p(\mathbb T)$ $(1 \leq p <\infty)$ and $n \in \mathbb N$, let
\[
(E_ng)(s)\coloneqq
\frac1{|I_j^n|}\int_{I_j^n}g(t)\,dt,
\qquad s\in I_j^n,
\]
be the step function obtained by calculating the average of $g$ on each $I_j^n$.
Jensen’s inequality gives $\|E_ng\|_{L^p}\le\|g\|_{L^p}$, and from the Lebesgue differentiation theorem we have $E_ng \to g$ almost everywhere.
In fact, for $h=2^{-n}$,
\begin{equation}\label{eq:average}
\|E_ng-g\|_{L^p}^p
\le
\frac1h\int_{-h}^{h}
\|g(\cdot+r)-g\|_{L^p}^p\,dr,
\end{equation}
which goes to $0$ as $n \to \infty$.
This is true also for any translate of $g$.
When $g=\tau$, as varying the base point $z_0\in\Gamma$ shifts $\tau$, this convergence is uniform in $z_0$.

Let $v_n\coloneqq E_n\tau$ and $u_n\coloneqq v_n/|v_n|$ be the step functions equal to $\tau_{I^n_j}$ and $u^n_j$ on the interior of $I^n_j$.
By Lebesgue's differentiation theorem $v_n\to\tau$ almost everywhere.
Since $|\tau|=1$, $u_n\to\tau$ almost everywhere and from dominated convergence $u_n\to\tau$ in $L^p(\mathbb T)$ for $1\le p<\infty$.

\subsection{The main estimate}
We will prove \eqref{eq:intro-main} and find an estimate for the tails $n\ge N$.
We estimate the turning angles by applying Lemma~\ref{lem:averages} to adjacent dyadic intervals.
Conversely, we approximate $\tau$ by step functions equal to the chord directions of $\Gamma_n$ and estimate the approximation error in terms of the turning angles.
\begin{theorem}\label{thm:main}
Let $1<p<\infty$.
There exists a constant $C_p\ge1$ such that for any rectifiable Jordan curve $\Gamma\subset\mathbb C$ of length $1$, any $z_0\in\Gamma$, and any $N\ge1$,
\begin{equation}\label{eq:main}
C_p^{-1}\,\mathcal S_p(\tau;2^{-N})\le\Theta_p(\Gamma,z_0;N)\le C_p\,\mathcal S_p(\tau;2^{-N}),
\end{equation}
where both sides may be infinite.
In particular,
\[
C_p^{-1}\|\tau\|_{B_p}^p\le\Theta_p(\Gamma,z_0)\le C_p\|\tau\|_{B_p}^p.
\]
\end{theorem}

\begin{proof}
We prove the lower bound first.
For a dyadic interval $J$, let $\theta_J$ denote the angle between the chord directions of its two children.
By Lemma~\ref{lem:cone}, $|u_{m+1}-u_m|\le\theta_J$ almost everywhere on each interval $J$ of generation $m$.
Since $u_m\to\tau$ in $L^p(\mathbb T)$, for $I=I_j^n$ the triangle inequality gives
\[
\Bigl(\fint_I|\tau-u_I|^p\Bigr)^{1/p}
\le\sum_{k\ge0}\Bigl(2^{-k}\sum_{J\subset I,\,|J|=2^{-k}|I|}\theta_J^p\Bigr)^{1/p},
\]
where the inner sum is over dyadic intervals.
Each dyadic interval has at most one ancestor at depth $k$, and $\theta_J$ is a turning angle of the generation following that of $J$.
Summing over intervals of generation $n\ge N$ and applying Minkowski's inequality in $\ell^p$, we obtain
\begin{equation}\label{eq:dyadic-error}
\begin{aligned}
\Bigl(\sum_{n\ge N}\sum_j\fint_{I_j^n}|\tau-u_j^n|^p\Bigr)^{1/p}
&\le\sum_{k\ge0}2^{-k/p}\Theta_p(\Gamma,z_0;N+1)^{1/p}\\
&=(1-2^{-1/p})^{-1}\Theta_p(\Gamma,z_0;N+1)^{1/p}.
\end{aligned}
\end{equation}

Let $s,t\in\mathbb T$ such that $0<|s-t|\le2^{-N}$, and let $n\ge N$ be such that $2^{-n-1}<|s-t|\le2^{-n}$.
If $s\in I^n_j$, then $t$ is in $I^n_{j-1}$, $I^n_j$, or $I^n_{j+1}$, and $|s-t|^{-2}<2^{2n+2}$.
Let $I=I^n_j$ and $J=I^n_{j+i}$ where $i\in\{-1,0,1\}$. Let $\theta$ be $\theta(n,j)$, $0$, or $\theta(n,j+1)$ according as $i=-1,0,1$.
Since
\[
|\tau(s)-\tau(t)|\le|\tau(s)-u_I|+|u_I-u_J|+|u_J-\tau(t)|,
\]
using \eqref{eq:angle}, we obtain
\[
2^{2n}\iint_{I\times J}|\tau(s)-\tau(t)|^p\,ds\,dt
\le3^{p-1}\Bigl(\fint_I|\tau-u_I|^p+\fint_J|\tau-u_J|^p+\theta^p\Bigr).
\]
Summing over all such pairs of intervals and $n\ge N$, every local error term is counted at most six times and every turning angle is counted at most twice.
Hence, by \eqref{eq:dyadic-error}, we have
\[
\mathcal S_p(\tau;2^{-N})
\le4\cdot3^{p-1}\bigl(6(1-2^{-1/p})^{-p}+2\bigr)\Theta_p(\Gamma,z_0;N).
\]
This shows the lower bound in \eqref{eq:main}.

To find the upper bound we apply Lemma~\ref{lem:averages} with normalized Lebesgue measures $d\mu(s)=ds/|I_j^n|=2^n\,ds$ on $I^n_j$ and $d\nu(t)=dt/|I_{j+1}^n|=2^n\,dt$ on $I^n_{j+1}$, with restrictions $\xi=\tau|_{I_j^n}$ and $\eta=\tau|_{I_{j+1}^n}$ of $\tau$.
We obtain
\begin{equation}\label{eq:adjacent}
\theta(n,j+1)^p\le(2\pi)^p\,2^{2n}\int_{I^n_j}\int_{I^n_{j+1}}|\tau(s)-\tau(t)|^p\,dt\,ds.
\end{equation}
Take $s\ne t$.
Aside from endpoints, there is at most one $j$ for each $n$ with $s\in I^n_j$ and $t\in I^n_{j+1}$.
This occurs only if $|s-t|\le2^{1-n}$.
If $n_1$ is the largest integer with $2^{-n_1}\ge|s-t|/2$, then $\sum_{n\le n_1}2^{2n}\le\frac43\,2^{2n_1}\le\frac{16}3|s-t|^{-2}$.
Hence
\[
\sum_{n\ge N}2^{2n}\sum_j\mathbf 1_{I^n_j}(s)\,\mathbf 1_{I^n_{j+1}}(t)\le\frac{16}{3}\,\frac{\mathbf 1_{\{|s-t|\le2^{1-N}\}}}{|s-t|^2}.
\]
Summing \eqref{eq:adjacent} over $j$ and $n\ge N$, using Tonelli's theorem, we get $\Theta_p(\Gamma,z_0;N)\le\frac{16}{3}(2\pi)^p\,\mathcal S_p(\tau;2^{1-N})$.

Furthermore, for $0<r\le1/4$, using \eqref{eq:translation} and the triangle inequality, we obtain
\[
\begin{aligned}
\mathcal S_p(\tau;2r)
&=\int_0^r\|\tau(\cdot+2\rho)-\tau\|_{L^p}^p\,\frac{d\rho}{\rho^2}\\
&\le2^p\int_0^r\|\tau(\cdot+\rho)-\tau\|_{L^p}^p\,\frac{d\rho}{\rho^2}\\
&=2^{p-1}\mathcal S_p(\tau;r).
\end{aligned}
\]
For $N=1$, we have $\mathcal S_p(\tau;1)=\mathcal S_p(\tau;1/2)$ by definition.
Thus we obtain \eqref{eq:main} with $C_p=\max\{4\cdot3^{p-1}(6(1-2^{-1/p})^{-p}+2),\,2^{p-1}\frac{16}{3}(2\pi)^p\}$.
\end{proof}

\begin{corollary}\label{cor:chord-arc}
Let $1<p<\infty$.
If $\Theta_p(\Gamma,z_0)<\infty$ for a point $z_0\in\Gamma$, then $\tau\in B_p(\mathbb T)$, $\sup_{z\in\Gamma}\Theta_p(\Gamma,z)<\infty$, and $\Gamma$ is an asymptotically smooth chord-arc curve.
Moreover,
\[
\lim_{N\to\infty}\sup_{z\in\Gamma}\Theta_p(\Gamma,z;N)=0.
\]
\end{corollary}

\begin{proof}
By Theorem~\ref{thm:main}, we have $\tau\in B_p(\mathbb T)$.
Since changing the base point of $\tau$ simply translates $\tau$ and does not change $\|\tau\|_{B_p}$, Theorem~\ref{thm:main} also yields $\Theta_p(\Gamma,z)\le C_p^2\,\Theta_p(\Gamma,z_0)$ for all $z\in\Gamma$.
In addition, $\mathcal S_p(\tau;r)\to0$ as $r\to0$.
Since $\mathcal S_p(\tau;r)$ is invariant under translations of $\tau$, it follows from \eqref{eq:main} that $\Theta_p(\Gamma,z;N)\to0$ as $N\to\infty$ uniformly in $z\in\Gamma$.
Let $I=[s,t]$ be an interval of length at most $1/2$. The distance between any two points in $I$ is also at most $|I|$.
By Jensen's inequality, we have
\[
\fint_I|\tau-\tau_I|^p\le\frac1{|I|^2}\iint_{I\times I}|\tau(s')-\tau(t')|^p\,ds'\,dt'\le\mathcal S_p(\tau;|I|).
\]
Since $|\tau|=1$, we have $1-|\tau_I|\le\fint_I|\tau-\tau_I|$, and therefore
\begin{equation}\label{eq:as}
1-\frac{|\gamma(t)-\gamma(s)|}{|t-s|}\le\mathcal S_p(\tau;|t-s|)^{1/p}.
\end{equation}
Now choose $r_0>0$ such that $\mathcal S_p(\tau;r_0)\le2^{-p}$.
If $|s-t|\le r_0$, then $|\gamma(s)-\gamma(t)|\ge|s-t|/2$.
We use compactness and injectivity of $\gamma$ to bound from below the distance $|\gamma(s)-\gamma(t)|$ for $|s-t|\ge r_0$.
Thus $\Gamma$ is chord-arc.
This in particular implies that the length of the shorter arc between two points of $\Gamma$ converges to zero uniformly, as their distance converges to zero.
Thus, by \eqref{eq:as}, $\Gamma$ is asymptotically smooth.
\end{proof}

\begin{remark}
Theorem~\ref{thm:main} and Corollary~\ref{cor:chord-arc} hold for rectifiable Jordan curves in $\mathbb R^d$, where $d\ge2$.
The constants in \eqref{eq:main} do not depend on the dimension $d$.
Lemma~\ref{lem:cone} is proved in a two-dimensional subspace.
The remaining estimates only use Euclidean norms and inner products.
\end{remark}

\begin{remark}
In \eqref{eq:dyadic-error}, the local approximation error is bounded using only the angles $\theta(n+1,2j+1)$ between the two halves of a dyadic arc, while all the turning angles are used to estimate the Besov seminorm.
Let $\Gamma$ be the square of side length $1/4$ with a vertex at $z_0$.
Its vertices are $z^n_j$ for $n\ge2$.
For $n\ge3$, none of them is the midpoint of an arc $\Gamma^{n-1}_j$.
Therefore, all the angles $\theta(n,2j+1)$ are zero for $n\ge3$.
On the other hand, for all generations $n\ge2$, the turning angles at all corners are $\pi/2$.
Thus, the angles between the two halves of dyadic arcs are $p$-summable, but $\Theta_p(\Gamma,z_0)=\infty$.
\end{remark}
Corollary~\ref{cor:chord-arc} shows that curves are chord-arc when their angle sum is finite.
Below is an example of curves where the chord-arc constant is not bounded by the angle sum.

\begin{proposition}\label{prop:pinching}
Let $1<p<\infty$.
There are smooth Jordan curves $\Gamma_\varepsilon\subset\mathbb C$ of length $1$ for $0<\varepsilon\le1$, such that $\Theta_p(\Gamma_\varepsilon,z)$ is bounded uniformly in $\varepsilon$ and $z\in\Gamma_\varepsilon$.
As $\varepsilon\to0$, the chord-arc constants of $\Gamma_\varepsilon$ tend to infinity, as do the bounded-turning constants of $\Gamma_\varepsilon$.
\end{proposition}

\begin{proof}
For $0<\varepsilon\le1$ consider
\[
q_\varepsilon(t)\coloneqq\cos t+i\sin t\,(\varepsilon+\cos^2t),\qquad0\le t\le2\pi.
\]
The upper and lower parts of $q_\varepsilon$ are $y=\pm\sqrt{1-x^2}\,(\varepsilon+x^2)$, $-1\le x\le1$, respectively.
They only meet at the endpoints, making $q_\varepsilon$ a Jordan curve.
Also,
\[
q_\varepsilon'(t)=-\sin t+i\cos t\,(\varepsilon+3\cos^2t-2).
\]
The derivative $q_\varepsilon'(t)$ does not vanish even when $\varepsilon=0$.
Indeed, if $\sin t=0$, then its imaginary part is $\pm(1+\varepsilon)$.
By compactness, $|q_\varepsilon'|$ is bounded below by a positive constant independent of $\varepsilon\in[0,1]$.
Derivatives of any fixed order of $q_\varepsilon$ are bounded, independently of $\varepsilon$, and the lengths $L_\varepsilon$ are bounded above and below by positive constants.

Let $\Gamma_\varepsilon\coloneqq L_\varepsilon^{-1}q_\varepsilon([0,2\pi])$.
Then there is a Lipschitz constant of unit tangent vectors of any arclength parametrization of $\Gamma_\varepsilon$ independent of $\varepsilon$.
The seminorms $\|\tau\|_{B_p}^p$ are also bounded by a constant times $\iint_{\mathbb T\times\mathbb T}|s-t|^{p-2}\,ds\,dt<\infty$, so Theorem~\ref{thm:main} provides a uniform bound.
Moreover, the distance between the points $q_\varepsilon(\pi/2)=i\varepsilon$ and $q_\varepsilon(3\pi/2)=-i\varepsilon$ is $2\varepsilon$.
Because $q_\varepsilon(t+\pi)=-q_\varepsilon(t)$, both curves joining them have length $L_\varepsilon/2$.
This shows that the chord-arc constant of $\Gamma_\varepsilon$ is bounded below by $L_\varepsilon/(4\varepsilon)$.

As $\varepsilon \to 0$ the curves $\Gamma_\varepsilon$ tend to a limit curve touching itself tangentially at the origin.
The distance of the points $\pm i\varepsilon/L_\varepsilon$ on $\Gamma_\varepsilon$ is $2\varepsilon/L_\varepsilon$.
The two subarcs of $\Gamma_\varepsilon$ connecting these points contain the points $\pm1/L_\varepsilon$, respectively.
Hence their diameter is at least $1/L_\varepsilon$.
Therefore the bounded-turning constant of $\Gamma_\varepsilon$ is at least $1/(2\varepsilon)$.
\end{proof}

\subsection{The Besov scale}\label{sec:besov}
We also consider the homogeneous Besov spaces $B^s_{p,q}(\mathbb T)$ with $0<s<1$.
For $1\le p<\infty$ and $n\ge1$, set
\[
\Theta_{p,n}\coloneqq\Bigl(2^{-n}\sum_j\theta(n,j)^p\Bigr)^{1/p},
\qquad
\Theta_{\infty,n}\coloneqq\max_j\theta(n,j).
\]
This is the $L^p(\mathbb T)$ norm of the step function equal to $\theta(n,j)$ on $I^n_j$.
For $1\le p\le\infty$, $f\in L^p(\mathbb T)$ and $0<r\le1$, define
\[
\omega_p(f,r)\coloneqq\sup_{0<\rho\le r}\|f(\cdot+\rho)-f\|_{L^p(\mathbb T)}.
\]
For $0<s<1$ and $0<q\le\infty$, the classical $B^s_{p,q}(\mathbb T)$ seminorm (quasi-seminorm if $0<q<1$) is equivalent to $\|(2^{ns}\omega_p(f,2^{-n}))_{n\ge0}\|_{\ell^q}$, with
\begin{align*}
\Vert f \Vert_{B^s_{p,q}}&\coloneqq\left(2\int_0^{1/2}\|f(\cdot+\rho)-f\|_{L^p(\mathbb T)}^q\,\frac{d\rho}{\rho^{1+sq}}\right)^{1/q},\qquad 0<q<\infty;\\
\Vert f \Vert_{B^s_{p,\infty}}&\coloneqq\sup_{0<\rho \leq 1/2}\frac{\|f(\cdot+\rho)-f\|_{L^p(\mathbb T)}}{\rho^s}.
\end{align*}
See e.g. \cite[Section~2.5.12 and Chapter~9]{Triebel}.

\begin{theorem}\label{thm:besov}
Let $1\le p\le\infty$, $0<s<1$, and $0<q\le\infty$.
There exists a constant $C\ge1$, which depends only on $s$, $p$ and $q$, such that for every rectifiable Jordan curve $\Gamma\subset\mathbb C$ of length $1$, every $z_0\in\Gamma$, and every $N\ge1$,
\[
C^{-1}\bigl\|\bigl(2^{ns}\omega_p(\tau,2^{-n})\bigr)_{n\ge N}\bigr\|_{\ell^q}
\le\bigl\|\bigl(2^{ns}\Theta_{p,n}\bigr)_{n\ge N}\bigr\|_{\ell^q}
\le C\bigl\|\bigl(2^{ns}\omega_p(\tau,2^{-n})\bigr)_{n\ge N-1}\bigr\|_{\ell^q}.
\]
As a consequence, $\tau\in B^s_{p,q}(\mathbb T)$ if and only if the middle expression is finite for some $z_0\in\Gamma$. In this case, the middle expression is bounded uniformly in $z_0$.
\end{theorem}
If $1<p<\infty$, $s=1/p$, and $q=p$, then $2^{n/p}\Theta_{p,n}=(\sum_j\theta(n,j)^p)^{1/p}$, and Theorem~\ref{thm:besov} gives the second assertion of Theorem~\ref{thm:main}.

\begin{proof}
To show the first inequality we can assume the middle term is finite. This means $\sum_{k\ge N}\Theta_{p,k}<\infty$ since $s>0$.
According to Lemma~\ref{lem:cone}, $|u_{k+1}-u_k|\le\theta(k+1,2j+1)$ almost everywhere on $I^k_j$.
Integrating over $I^k_j$ and summing over $j$, we obtain
\[
\|u_{k+1}-u_k\|_{L^p}^p\le2^{-k}\sum_j\theta(k+1,2j+1)^p\le2\Theta_{p,k+1}^p
\]
for $p<\infty$.
For $p=\infty$ the pointwise inequality $|u_{k+1}-u_k|\le\Theta_{\infty,k+1}$ follows from Lemma~\ref{lem:cone}.
In both cases $u_k$ converges in $L^p(\mathbb T)$ and, since $u_k\to\tau$ almost everywhere, we have
\[
\|\tau-u_m\|_{L^p}\le2\sum_{k\ge m+1}\Theta_{p,k}.
\]
For $0<r\le2^{-m}$, up to a set of measure zero, $u_m(s+r)$ differs from $u_m(s)$ only if the arc from $s$ to $s+r$ crosses a partition point, and the jump is bounded by the turning angle there.
Hence $\|u_m(\cdot+r)-u_m\|_{L^p}\le\Theta_{p,m}$ for both $p<\infty$ and $p=\infty$.
Writing
\[
\tau(\cdot+r)-\tau=(\tau-u_m)(\cdot+r)+u_m(\cdot+r)-u_m+u_m-\tau,
\]
we obtain $\|\tau(\cdot+r)-\tau\|_{L^p}\le4\sum_{k\ge m}\Theta_{p,k}$ for $2^{-m-1}<r\le2^{-m}$.
Taking the supremum over $m\ge n$ yields
\[
2^{ns}\omega_p(\tau,2^{-n})\le4\sum_{k\ge n}2^{-(k-n)s}\,2^{ks}\Theta_{p,k}.
\]
For $1\le q<\infty$, we get the first inequality by using Young’s inequality for sequences with the kernel $(2^{-ks})_{k\ge0}$.
The $\ell^1$ norm of this kernel is $(1-2^{-s})^{-1}$.
For $q<1$, this follows from the subadditivity of $x\mapsto x^q$.
The case $q=\infty$ is trivial.
For the second inequality, first assume $p<\infty$.
Except for the boundary points, any point $(s',t')\in I^n_j\times I^n_{j+1}$ is of the form $t'=s'+r\pmod1$ with $0<r<2^{1-n}$.
For different $j$ these sets of pairs $(s',r)$ are disjoint.
Summing \eqref{eq:adjacent} over $j$, we get
\[
\Theta_{p,n}^p\le(2\pi)^p\,2^n\int_0^{2^{1-n}}\|\tau(\cdot+r)-\tau\|_{L^p}^p\,dr\le2(2\pi)^p\,\omega_p(\tau,2^{1-n})^p.
\]
For $p=\infty$, it follows from Lemma~\ref{lem:averages} that $\Theta_{\infty,n}\le2\pi\,\omega_\infty(\tau,2^{1-n})$.
In both cases, we get $2^{ns}\Theta_{p,n}\le4\pi\,2^s\,2^{(n-1)s}\omega_p(\tau,2^{1-n})$. Taking the $\ell^q$ norm over $n\ge N$ completes the proof.
\end{proof}
If $p=q=\infty$, the condition $\tau\in B^s_{\infty,\infty}(\mathbb T)$ is equivalent to $\tau$ being $s$-H\"older continuous.
Below we also analyze the case $s=1$.

\begin{corollary}\label{cor:holder}
Let $0<s\le1$.
The arc length parametrization $\gamma$ belongs to $C^{1,s}(\mathbb T)$, i.e. $\Gamma$ is a $C^{1,s}$ curve, if and only if
\[
\sup_{n\ge1}2^{ns}\max_j\theta(n,j)<\infty
\]
for some $z_0\in\Gamma$.
This supremum is comparable to the $s$-H\"older seminorm of $\gamma'$ with constants depending only on $s$, uniformly in $z_0$.
\end{corollary}

\begin{proof}
If $s<1$, this is Theorem~\ref{thm:besov} with $p=q=\infty$, $N=1$, together with the fact that the H\"older seminorm of $\gamma'$ is equivalent to $\sup_{n\ge1}2^{ns}\omega_\infty(\tau,2^{-n})$.
If $s=1$ and $\tau$ is Lipschitz with constant $L$, then Lemma~\ref{lem:averages} gives $\theta(n,j+1)\le2\pi\cdot2^{1-n}L$.
If on the other hand $2^n\max_j\theta(n,j)\le M$ for all $n$, then let $U_n$ be the continuous piecewise affine map with $U_n(j2^{-n})=u^n_j$.
Then $U_n$ is $M$-Lipschitz and $|U_n-u_n|\le M2^{-n}$.
It follows that $U_n\to\tau$ almost everywhere.
By the Arzel\`a-Ascoli theorem, there is a subsequence of $U_n$ converging uniformly to a limit, which is $M$-Lipschitz and almost everywhere equal to $\tau=\gamma'$.
Therefore, $\gamma\in C^{1,1}(\mathbb T)$.
\end{proof}

\begin{remark}
Let $\Gamma$ be a Jordan polygon.
Then for sufficiently large $n$, $\Theta_{p,n}$ is comparable to $2^{-n/p}$.
For large $n$, every corner of $\Gamma$ results in at most two non-zero turning angles of $\Gamma_n$. Following the proof of Lemma~\ref{lem:cone}, their sum is equal to the turning angle of $\Gamma$ at that corner.
Therefore, the middle term in Theorem~\ref{thm:besov} is finite if and only if $s<1/p$ or $s=1/p$ and $q=\infty$.
Hence, finiteness at the endpoint $s=1/p$, $q=\infty$ does not imply that $\Gamma$ is asymptotically smooth.
\end{remark}

\subsection{Quasisymmetric reparametrizations}\label{sec:nonuniform}

\begin{theorem}\label{thm:qs-sampling}
Let $1<p<\infty$, and let $h$ be an orientation-preserving quasisymmetric homeomorphism of $\mathbb T$.
For $n\ge1$, consider the polygon with vertices $\gamma(h(j2^{-n}))$, $0\le j<2^n$.
The sum of the $p$-th powers of the turning angles of these polygons over $n\ge1$ is comparable to $\|\tau\|_{B_p}^p$, with constants depending only on $p$ and the quasisymmetry constant of $h$.
\end{theorem}

\begin{proof}
Let $\mathcal P_n\coloneqq\{h(I_j^n)\colon 0\le j<2^n\}$ and $\mathcal P\coloneqq\{\mathcal P_n\}_{n\ge1}$.
Let $I$ and $J$ be consecutive intervals of $\mathcal P_n$. Let $\theta(I,J)$ be the angle between $u_I$ and $u_J$.
We write $\Theta_p(\mathcal P)$ for the sum over all generations of the $p$-th powers of these angles, pairing each interval with its next neighbor in cyclic order.
Each interval in $\mathcal P_n$ is split into two intervals in $\mathcal P_{n+1}$, called its children.
Since adjacent dyadic intervals are mapped to intervals of comparable length by $h$, there exist constants $0<\eta\le1/2$ and $M\ge1$ determined by the quasisymmetry constant of $h$ such that
\begin{equation}\label{eq:local-mesh}
\begin{aligned}
&\eta|I|\le|J|\le(1-\eta)|I|&&\text{if $J$ is a child of $I$},\\
&M^{-1}\le\frac{|I|}{|J|}\le M&&\text{if $I,J\in\mathcal P_n$ are consecutive}.
\end{aligned}
\end{equation}
Set $q\coloneqq1-\eta$.
In this proof, $C$ depends only on $p$, $\eta$, and $M$.

To establish the upper bound, let $s,t\in\mathbb T$ be different points that are not endpoints of any partition.
Let $I_n$ be the interval of $\mathcal P_n$ which contains $s$, and $J_n$ be the next interval in cyclic order.
If $t\in J_n$, then $|s-t|\le(1+M)|I_n|$ and $(|I_n|\,|J_n|)^{-1}\le M|I_n|^{-2}$.
If $t\in J_n$ for some $n$, let $m$ be the largest such generation, which exists since $|I_{n+1}|\le q|I_n|$ and $s\ne t$. Then
\[
\sum_{n:\,t\in J_n}\frac1{|I_n|\,|J_n|}
\le\frac{M}{1-q^2}|I_m|^{-2}
\le\frac{M(1+M)^2}{1-q^2}|s-t|^{-2}.
\]
The final bound also holds if the sum is empty.
By Lemma~\ref{lem:averages},
\[
\theta(I,J)^p\le\frac{(2\pi)^p}{|I|\,|J|}\iint_{I\times J}|\tau(s)-\tau(t)|^p\,ds\,dt.
\]
Summing over consecutive pairs of all generations and applying Tonelli's theorem we get $\Theta_p(\mathcal P)\le C\|\tau\|_{B_p}^p$.

For the reverse estimate, let $\mathcal P_*\coloneqq\bigcup_{n\ge1}\mathcal P_n$ and set $e_I\coloneqq\fint_I|\tau-u_I|^p$.
Let $\theta_I$ be the angle between the chord directions of the children of $I$, and let $V_n$ be the step function on $\mathbb T$ which is equal to $u_I$ on $I\in\mathcal P_n$.
Since the mesh tends to zero, $V_n\to\tau$ in $L^p(\mathbb T)$.
By Lemma~\ref{lem:cone} and the triangle inequality, for $I\in\mathcal P_n$ we have
\[
e_I^{1/p}
\le\sum_{k\ge0}\Bigl(\sum_{J\in\mathcal P_{n+k},\,J\subset I}\frac{|J|}{|I|}\theta_J^p\Bigr)^{1/p}.
\]
Since $|J|/|I|\le q^k$ and each $J$ has at most one ancestor at depth $k$, applying Minkowski's inequality in $\ell^p$ we obtain
\[
\Bigl(\sum_{I\in\mathcal P_*}e_I\Bigr)^{1/p}
\le\sum_{k\ge0}q^{k/p}\Bigl(\sum_{J\in\mathcal P_*}\theta_J^p\Bigr)^{1/p}
\le (1-q^{1/p})^{-1}\Theta_p(\mathcal P)^{1/p}.
\]

Let $s$ and $t$ be as above and let $r\coloneqq|s-t|$. Let $n\ge1$ be the largest integer such that $|I_n|\ge Mr$, or let $n=1$ if no such integer exists.
Let $I=I_n$ and $J$ be the interval of $\mathcal P_n$ that contains $t$.
In the first case we have $\eta|I_n|\le|I_{n+1}|<Mr$ and the lengths of the two neighbors of $I_n$ are at least $r$.
In the second case, $|I_1|<Mr$ and $\mathcal P_1$ contains only two intervals.
Thus, in both cases, $r>\eta|I|/M$ and $J$ is either $I$ itself or one of the neighbors of $I$.
The product $\mathbb T\times\mathbb T$, modulo a set of measure zero, is covered by the union of sets of the form
\[
E_{I,J}\coloneqq\{(s,t)\in I\times J:|s-t|>\eta|I|/M\},
\]
where $I$ and $J$ are intervals of the same generation and are either the same or neighbors.
With $\theta(I,I)\coloneqq0$, the inequality
\[
|\tau(s)-\tau(t)|\le|\tau(s)-u_I|+\theta(I,J)+|u_J-\tau(t)|
\]
and the comparability of $|I|$ and $|J|$ give
\[
\iint_{E_{I,J}}\frac{|\tau(s)-\tau(t)|^p}{|s-t|^2}\,ds\,dt
\le C\bigl(e_I+e_J+\theta(I,J)^p\bigr).
\]
Since each interval has at most two neighbors, if we sum over all such pairs and use the estimate for $\sum_Ie_I$, we get
\[
\|\tau\|_{B_p}^p\le C\Theta_p(\mathcal P).
\]
\end{proof}

Using the same ideas we can also show that if $h$ is an orientation preserving quasisymmetric homeomorphism of $\mathbb T$ such that $h$ and $h^{-1}$ are absolutely continuous, then
\begin{equation}\label{eq:qs-composition}
g\in B_p(\mathbb T)
\quad\Longleftrightarrow\quad
g\circ h\in B_p(\mathbb T).
\end{equation}
Indeed, suppose that $g\in B_p(\mathbb T)$ and set $a^n_j\coloneqq g_{h(I^n_j)}$.
From Jensen's inequality and the proof of the upper bound of Theorem~\ref{thm:qs-sampling} we have
\[
\sum_{n\ge1}\sum_j|a^n_{j+1}-a^n_j|^p
\le C\|g\|_{B_p}^p.
\]
Since $a^n_j$ is a convex combination of $a^{n+1}_{2j}$ and $a^{n+1}_{2j+1}$, we have
\[
\max_{i=0,1}|a^n_j-a^{n+1}_{2j+i}|
\le|a^{n+1}_{2j}-a^{n+1}_{2j+1}|.
\]
Using Lebesgue’s differentiation theorem and the fact that $h^{-1}$ is absolutely continuous, we see that the step functions equal to $a^n_j$ on $I^n_j$ converge almost everywhere to $g\circ h$.
We apply the argument used in \eqref{eq:dyadic-error} to these step functions, replacing the $L^p$ convergence by Fatou's lemma.
The covering argument following \eqref{eq:dyadic-error} then gives
\[
\|g\circ h\|_{B_p}^p
\le C_p\sum_{n\ge1}\sum_j|a^n_{j+1}-a^n_j|^p
\le C\|g\|_{B_p}^p,
\]
where $C$ depends only on $p$ and the quasisymmetry constant of $h$.
The converse follows by applying the same argument to $h^{-1}$.
For the corresponding results on $\mathbb R$, see \cite{Bourdaud,BourdaudSickel}.

\begin{remark}
The above Besov and H\"older criteria, including those for quasisymmetric reparametrizations, hold for rectifiable Jordan curves in $\mathbb R^d$, $d\ge2$, with the same constants.
\end{remark}

\section{The \texorpdfstring{$p$}{p}-Weil--Petersson Class}\label{sec:pwp}

Let $\Gamma$ be a bounded Jordan curve and $\Omega$ the bounded component of $\mathbb C\setminus\Gamma$. Let $f$ be a conformal map from $\mathbb D$ onto $\Omega$.
By Theorem~\ref{thm:main}, for rectifiable $\Gamma$, the angle condition holds if and only if $\tau\in B_p(\mathbb T)$.
The following Proposition~\ref{prop:bridge} relates this condition to $\log f'$.

\subsection{Analytic preliminaries}\label{sec:analytic-prelim}
Recall that $\mathbb D^*=\widehat{\mathbb C}\setminus\overline{\mathbb D}$.
We call $\Gamma$ a \emph{$p$-Weil--Petersson curve} for $1<p<\infty$ if $f$ can be extended to a quasiconformal map on $\widehat{\mathbb C}$ with complex dilatation $\mu$ such that
\[
\int_{\mathbb D^*}\,\frac{|\mu(z)|^p}{(|z|^2-1)^2}\,dx\,dy<\infty.
\]
For more details on the Weil--Petersson class and integrable Teichm\"uller spaces, we refer to \cite{Cui,Guo,TakhtajanTeo,Tang,ShenAJM}.

The analytic Besov space $\mathcal B_p(\mathbb D)$ consists of holomorphic functions $\varphi$ on $\mathbb D$ with
\[
\int_{\mathbb D}|\varphi'(z)|^p(1-|z|^2)^{p-2}\,dx\,dy<\infty.
\]
For a rectifiable $\Gamma$, we may normalize its length to $1$, since rescaling $\Gamma$ preserves the angle sums and changes $\log f'$ only by an additive constant.
A function $g\in L^1(\mathbb T)$ belongs to $\mathrm{VMO}(\mathbb T)$ if the mean oscillation $\fint_I|g(t)-g_I|\,dt$ of $g$ over intervals $I$ tends to zero as $|I|\to0$ uniformly with respect to $I$.
The space $\mathrm{VMOA}(\mathbb D)$ consists of those functions in the Hardy space $H^1(\mathbb D)$ whose boundary functions belong to $\mathrm{VMO}(\mathbb T)$.
Any function in $\mathrm{VMOA}(\mathbb D)$ is the Poisson integral of its boundary function.
The inclusion $B_p(\mathbb T) \subset \mathrm{VMO}(\mathbb T)$ is continuous (see \cite[Proposition 2.2]{WeiMatsuzaki0}).

Since $f'$ is non-vanishing, we can choose an analytic branch of $\log f'$.
We use the following facts.
\renewcommand{\labelenumi}{\makebox[2em][c]{\textup{(\roman{enumi})}}}
\begin{enumerate}
\item Every function $\varphi\in\mathcal B_p(\mathbb D)$ is the Poisson integral of its boundary function $g\in B_p(\mathbb T)$.
Since $B_p(\mathbb T)\subset\mathrm{VMO}(\mathbb T)$, this gives $\mathcal B_p(\mathbb D)\subset\mathrm{VMOA}(\mathbb D)$.
On the other hand, if $g\in B_p(\mathbb T)$ has vanishing Fourier coefficients for all negative indices, then its Poisson integral belongs to $\mathcal B_p(\mathbb D)$.
Moreover, the Hilbert transform is bounded on $B_p(\mathbb T)$.
Consequently, a real function belongs to $B_p(\mathbb T)$ if and only if its harmonic conjugate does.
See \cite[Lemmas~2.2 and 2.3]{WeiMatsuzakiJGA}.
\item By \eqref{eq:qs-composition}, if $h$ is an orientation-preserving quasisymmetric homeomorphism of $\mathbb T$ and both $h$ and $h^{-1}$ are absolutely continuous, then $g\in B_p(\mathbb T)$ if and only if $g\circ h\in B_p(\mathbb T)$.
\item $\log f'\in\mathrm{VMOA}(\mathbb D)$ if and only if $\Gamma$ is asymptotically smooth \cite[Theorem~2]{Po78}.
Asymptotically smooth curves are rectifiable and chord-arc.
\item Let $\Gamma$ be a quasicircle.
In this case, $\Gamma$ is a $p$-Weil--Petersson curve if and only if $\log f'\in\mathcal B_p(\mathbb D)$.
This result is stated in \cite[Corollary~4.8]{MatsuzakiWeiArkiv} for a modified space which coincides with $\mathcal B_p(\mathbb D)$ for $p>1$.
For $p\ge2$ see also \cite{Guo,Tang}, and for the half-plane \cite[Theorem 7.1]{WeiMatsuzakiJGA}.
\end{enumerate}

\subsection{The characterization by turning angles}\label{sec:planar-characterization}
Even for a circle, the unit tangent cannot be expressed in the form $e^{i\beta}$, where $\beta$ is a continuous real valued function on $\mathbb{T}$.
Because of this, we look at $\log f'$ instead of a globally defined real tangent argument.

\begin{lemma}\label{lem:phase-lifting}
Let $1<p<\infty$ and let $\psi\in\mathrm{VMO}(\mathbb T)$ be real-valued.
Then $\psi\in B_p(\mathbb T)$ if and only if $e^{i\psi}\in B_p(\mathbb T)$.
\end{lemma}

\begin{proof}
Set $v\coloneqq e^{i\psi}$ and suppose that $v\in B_p(\mathbb T)$.
Since
\[
|e^{-i\psi_I}v_I-1|\le\fint_I|\psi-\psi_I|,
\]
for every sufficiently small interval $I$ we can choose a real number $b_I$ such that
\[
e^{ib_I}=\frac{v_I}{|v_I|},
\qquad
|b_I-\psi_I|<\pi/2.
\]
Then $|b_I-\psi_I|\to0$ uniformly as $|I|\to0$.
For adjacent dyadic intervals $I,J$ of the same generation and for a child $I'$ of $I$, we have
\[
|\psi_I-\psi_J|\le2\fint_{I\cup J}|\psi-\psi_{I\cup J}|,
\qquad
|\psi_{I'}-\psi_I|\le2\fint_I|\psi-\psi_I|.
\]
By the definition of $\mathrm{VMO}(\mathbb T)$, there exists $N\ge1$ such that the corresponding differences $|b_I-b_J|$ and $|b_{I'}-b_I|$ are less than $\pi$ whenever the intervals are of generation at least $N$.

For adjacent dyadic intervals $I,J$ of the same generation at least $N$, $|b_I-b_J|$ is the angle between $v_I$ and $v_J$.
By Lemma~\ref{lem:averages} and the proof of the upper bound in Theorem~\ref{thm:main}, we obtain
\[
\sum_{n\ge N}\sum_j|b_{I^n_{j+1}}-b_{I^n_j}|^p
\le C_p\mathcal S_p(v;2^{-N}).
\]
Moreover, if $I$ is of generation at least $N$ and $I'$ and $I''$ are its children, then Lemma~\ref{lem:cone} gives
\[
\max\{|b_I-b_{I'}|,|b_I-b_{I''}|\}
\le|b_{I'}-b_{I''}|.
\]
The step functions equal to $b_{I^n_j}$ on $I^n_j$ converge to $\psi$ almost everywhere.
As in the argument for \eqref{eq:qs-composition}, we apply the lower bound argument in Theorem~\ref{thm:main} and obtain
\[
\mathcal S_p(\psi;2^{-N})
\le C_p\sum_{n\ge N}\sum_j|b_{I^n_{j+1}}-b_{I^n_j}|^p
\le C_p\mathcal S_p(v;2^{-N}).
\]
Using the doubling estimate for $\mathcal S_p$ in the proof of Theorem~\ref{thm:main}, we obtain $\psi\in B_p(\mathbb T)$.
The converse follows from $|e^{ix}-e^{iy}|\le|x-y|$.
\end{proof}

\begin{proposition}\label{prop:bridge}
Let $1<p<\infty$ and let $\Gamma$ be a rectifiable Jordan curve. Let the length of $\Gamma$ be normalized to 1, and denote by $\tau$ its unit tangent.
Then $\tau\in B_p(\mathbb T)$ if and only if $\log f'\in\mathcal B_p(\mathbb D)$.
\end{proposition}

\begin{proof}
Assume that one of the two conditions holds.
By Theorem~\ref{thm:main}, Corollary~\ref{cor:chord-arc}, (i) and (iii), $\Gamma$ is an asymptotically smooth chord-arc curve and $\varphi\coloneqq\log f'\in\mathrm{VMOA}(\mathbb D)$.
Let $\psi\in\mathrm{VMO}(\mathbb T)$ be the boundary function of $\operatorname{Im}\varphi$.

We may assume that $\gamma$ traverses $\Gamma$ counterclockwise.
Let $h$ be the orientation-preserving homeomorphism of $\mathbb T$ defined by $f(e^{2\pi it})=\gamma(h(t))$.
Since $\Gamma$ is rectifiable, $f'\in H^1(\mathbb D)$ \cite[Theorem~6.8]{Pom}.
Then $h$ is absolutely continuous and $h'(t)=2\pi|f'(e^{2\pi it})|>0$ almost everywhere.
Hence $h^{-1}$ is also absolutely continuous, and differentiation gives
\begin{equation}\label{eq:phase}
\tau(h(t))=i\,e^{2\pi it}e^{i\psi(t)}
\qquad\text{for almost every }t\in\mathbb T.
\end{equation}
Since $\Gamma$ is a chord-arc curve, the boundary map of $f$ is quasisymmetric and $\gamma$ is bi-Lipschitz.
Thus $h$ is quasisymmetric.

By (ii), \eqref{eq:phase}, Lemma~\ref{lem:phase-lifting} and (i), we obtain
\[
\begin{aligned}
\tau\in B_p(\mathbb T)
&\Longleftrightarrow\tau\circ h\in B_p(\mathbb T)\\
&\Longleftrightarrow e^{i\psi}\in B_p(\mathbb T)\\
&\Longleftrightarrow\psi\in B_p(\mathbb T)\\
&\Longleftrightarrow\varphi\in\mathcal B_p(\mathbb D),
\end{aligned}
\]
where the second equivalence follows from the fact that multiplication by $e^{\pm2\pi it}$ preserves $B_p(\mathbb T)\cap L^\infty(\mathbb T)$.
\end{proof}

\begin{remark}
The proof of $(4)\Rightarrow(3)$ of Theorem~1.8 in \cite[Section~8]{BishopRMI} also gives another proof of the fact that $\psi\in B_2(\mathbb T)$ if $\psi\in\mathrm{VMO}(\mathbb T)$ is real-valued and $e^{i\psi}\in B_2(\mathbb T)$.
\end{remark}
The scale $2^{-N}$ in the proof of Lemma~\ref{lem:phase-lifting} depends on the modulus of mean oscillation of $\psi$, and the constant in \eqref{eq:qs-composition} depends on the quasisymmetry constant of $h$.
Therefore, Proposition~\ref{prop:bridge} is qualitative.
The proof of Theorem~\ref{thm:main} does not use Proposition~\ref{prop:bridge}. Therefore, the constants depend only on $p$.
With the analytic condition (iv), the results allow us to characterize the curve by turning angles.

\begin{theorem}\label{thm:pwp}
Let $1<p<\infty$.
A bounded Jordan curve $\Gamma\subset\mathbb C$ is a $p$-Weil--Petersson curve if and only if $\Gamma$ is rectifiable and there exists $z_0\in\Gamma$ such that $\Theta_p(\Gamma,z_0)<\infty$.
In this case $\sup_{z\in\Gamma}\Theta_p(\Gamma,z)<\infty$.
\end{theorem}

\begin{proof}
Let $\Gamma$ be a $p$-Weil--Petersson curve.
In this case $\Gamma$ is a quasicircle and, by (iv), $\log f'\in\mathcal B_p(\mathbb D)$.
Hence $\log f'\in\mathrm{VMOA}(\mathbb D)$, so $\Gamma$ is rectifiable by (iii).
Proposition~\ref{prop:bridge} and Theorem~\ref{thm:main} now show that $\sup_{z\in\Gamma}\Theta_p(\Gamma,z)<\infty$.

Conversely, suppose that $\Gamma$ is rectifiable and $\Theta_p(\Gamma,z_0)<\infty$ for some $z_0$.
By Corollary~\ref{cor:chord-arc}, we obtain in particular that $\tau\in B_p(\mathbb T)$ and that $\Gamma$ is chord-arc, hence a quasicircle.
By Proposition~\ref{prop:bridge}, we obtain that $\log f'\in\mathcal B_p(\mathbb D)$ and by (iv) $\Gamma$ is a $p$-Weil--Petersson curve.
\end{proof}
For chord-arc curves, the vertices can also be chosen at points of equal harmonic measure.

\begin{corollary}\label{cor:harmonic}
Let $1<p<\infty$, let $\Gamma\subset\mathbb C$ be a chord-arc Jordan curve with bounded complementary domain $\Omega$, and let $f\colon\mathbb D\to\Omega$ be conformal.
For $a\in\mathbb T$ and $n\ge1$, consider the polygon with vertices $f(e^{2\pi i(a+j2^{-n})})$, $0\le j<2^n$.
Then $\Gamma$ is a $p$-Weil--Petersson curve if and only if the sum over $n\ge1$ of the $p$-th powers of the turning angles of these polygons is finite for some $a\in\mathbb T$.
In this case the sums are bounded uniformly in $a$.
\end{corollary}

\begin{proof}
We can assume that the length of $\Gamma$ is 1, choose the counterclockwise orientation of $\gamma$ and write $f(e^{2\pi it})=\gamma(h(t))$.
As in the proof of Proposition~\ref{prop:bridge}, $h$ is quasisymmetric and the same is true for $t\mapsto h(t+a)$ with the same constant.
By Theorem~\ref{thm:qs-sampling}, the angle sums are uniformly comparable with $\|\tau\|_{B_p}^p$ for any $a$.
This together with Proposition~\ref{prop:bridge} and (iv) yields the assertion.
\end{proof}

\section{Excess Length, Curvature, and the Circle}\label{sec:excess}

This section is dedicated to studying the polygons $\Gamma_n$ of a rectifiable Jordan curve $\Gamma$ of length $1$.
We first express the angle sum in terms of excess length $\Delta$.
We compute the limit of the rescaled angle sums as $n$ approaches infinity and find a lower bound.

\subsection{Excess length}\label{sec:length}
For an interval $I\subset\mathbb T$, including $\mathbb T$ itself, set $\delta(I)\coloneqq1-|\tau_I|$.
The excess length of $\gamma(I)$ equals $|I|\,\delta(I)$.
We compare excess lengths with the turning angles of the curves.
Let $K^n_j\coloneqq I^n_j\cup I^n_{j+1}$ for $n\ge1$, so that $\gamma(K^n_j)=\Gamma^n_j\cup\Gamma^n_{j+1}$.
If $n=1$, the unions are the whole curve, so $\Delta(\Gamma)=\ell(\Gamma)=1$.

\begin{theorem}\label{thm:excess}
For $1<p<\infty$,
let $\Gamma\subset\mathbb C$ be a rectifiable Jordan curve of length $1$ and let $z_0\in\Gamma$.
Then
\[
C_p^{-1}\,\Theta_p(\Gamma,z_0)\le\sum_{n\ge1}\sum_{j=0}^{2^n-1}\bigl(2^n\Delta(\Gamma^n_j\cup\Gamma^n_{j+1})\bigr)^{p/2}\le C_p\,\Theta_p(\Gamma,z_0).
\]
Therefore, if the sum in the middle is finite for some $z_0$, then $\tau \in B_p(\mathbb T)$ and $\Gamma$ is a $p$-Weil--Petersson curve.
\end{theorem}

\begin{proof}
We have $2^n\Delta(\gamma(K^n_j))=2\delta(K^n_j)$.
Let $I\subset\mathbb T$ be a proper interval. Then since $|\tau|=1$,
\[
\fint_I|\tau-u_I|^2
=2-2\langle\tau_I,u_I\rangle
=2\delta(I).
\]

Let $\theta_J$ be the angle between the chord directions of the two children of a dyadic interval $J$, as in the proof of Theorem~\ref{thm:main}.
For $I=I_j^n$, using the same estimate for $\tau-u_I$ in $L^2$, we obtain
\[
(2\delta(I))^{1/2}\le\sum_{k\ge0}\Bigl(2^{-k}\sum_{J\subset I,\,|J|=2^{-k}|I|}\theta_J^2\Bigr)^{1/2}.
\]
By Jensen's inequality if $p\ge2$, and the subadditivity of $x\mapsto x^{p/2}$ if $p<2$, we get
\[
\Bigl(2^{-k}\sum_J\theta_J^2\Bigr)^{p/2}
\le2^{-k\min\{1,p/2\}}\sum_J\theta_J^p.
\]
The sums here are over the same dyadic intervals.
Since each $J$ can have at most one ancestor at depth $k$, applying Minkowski's inequality in $\ell^p$ and summing over $k$ yields, for every $N\ge1$,
\begin{equation}\label{eq:dyadic-excess}
\sum_{n\ge N}\sum_j\delta(I_j^n)^{p/2}
\le C_p\,\Theta_p(\Gamma,z_0;N+1).
\end{equation}

Write $I=I_j^n$, $J=I_{j+1}^n$, and $K=K_j^n$.
Let $\theta=\theta(n,j+1)$ be the angle between $u_I$ and $u_J$.
We have $|u_I-u_J|\le\theta$. Thus
\[
\begin{aligned}
2\delta(K)
&\le\fint_K|\tau-u_I|^2\le\frac12\fint_I|\tau-u_I|^2
+\fint_J|\tau-u_J|^2+|u_I-u_J|^2\\
&\le\delta(I)+2\delta(J)+\theta^2,
\end{aligned}
\]
which implies
\[
\delta(K)^{p/2}
\le C_p\bigl(\delta(I)^{p/2}
+\delta(J)^{p/2}+\theta^p\bigr).
\]
Summing this over $n\ge1$ and $j$ and applying \eqref{eq:dyadic-excess} with $N=1$ gives the upper bound as every dyadic interval is counted twice.

To obtain the lower bound, apply Lemma~\ref{lem:averages} with exponent $2$:
\[
\begin{aligned}
\theta^2
&\le (2\pi)^2\fint_I\fint_J|\tau(s)-\tau(t)|^2\,dt\,ds\\
&\le4(2\pi)^2\fint_K\fint_K|\tau(s)-\tau(t)|^2\,ds\,dt\\
&=8(2\pi)^2(1-|\tau_K|^2)
\le16(2\pi)^2\delta(K).
\end{aligned}
\]
Summing over $n$ and $j$ after raising each side to the $p/2$-th power gives the lower bound.
The last statement follows from Theorems~\ref{thm:main} and~\ref{thm:pwp}.
\end{proof}

The perimeter of $\Gamma_n$ is $\ell(\Gamma_n)=\sum_j\operatorname{crd}(\Gamma_j^n)$, which gives
\[
  2^n\bigl(\ell(\Gamma)-\ell(\Gamma_n)\bigr)
  =\sum_j2^n\Delta(\Gamma_j^n)
  =\sum_j\delta(I_j^n).
\]
The formula in \cite[(4.2)]{BishopAnnals} is obtained by summing over $n$.
Bishop proved in \cite[Theorem~1.3]{BishopAnnals} that a rectifiable Jordan curve is Weil--Petersson if and only if
\[
  \sum_{n\ge1}2^n\bigl(\ell(\Gamma)-\ell(\Gamma_n)\bigr)<\infty
\]
where the bound is independent of $z_0$.
For $1<p<\infty$, define
\[
  \mathcal E_p(\Gamma,z_0)
  \coloneqq\sum_{n\ge1}\sum_{j=0}^{2^n-1}
       \bigl(2^n\Delta(\Gamma_j^n)\bigr)^{p/2}
  =\sum_{n\ge1}\sum_{j=0}^{2^n-1}
       \delta(I_j^n)^{p/2},
\]
where the dyadic arcs and the averages are determined by $z_0$.
When $p=2$, we have the perimeter sum.
Theorem~\ref{thm:excess} yields the following extension of Bishop’s result.

\begin{corollary}\label{cor:general-p}
Let $1<p<\infty$, and let $\Gamma\subset\mathbb C$ be a rectifiable Jordan curve of length $1$.
Let $\gamma\colon\mathbb T\to\Gamma$ be an arclength parametrization of $\Gamma$ with unit tangent $\tau$.
Then the following statements are equivalent.
\renewcommand{\labelenumi}{\makebox[2em][c]{\textup{(\roman{enumi})}}}
\begin{enumerate}
\item $\tau\in B_p(\mathbb T)$.
\item $\displaystyle \sup_{z_0\in\Gamma}\mathcal E_p(\Gamma,z_0)<\infty$.
\item $\mathcal E_p(\Gamma,\gamma(0))+\mathcal E_p(\Gamma,\gamma(1/3))<\infty$.
\item $\Gamma$ is a $p$-Weil--Petersson curve.
\end{enumerate}
\end{corollary}

\begin{proof}
If $\sigma\subset\sigma'$ then $\Delta(\sigma)\le\Delta(\sigma')$.
This is a consequence of the triangle inequality (see \cite[Corollary~10.3]{BishopAnnals}).
Since $\Gamma_j^n\subset\Gamma_j^n\cup\Gamma_{j+1}^n$, Theorem~\ref{thm:excess} yields
\[
  \mathcal E_p(\Gamma,z_0)
  \le\sum_{n\ge1}\sum_j
       \bigl(2^n\Delta(\Gamma_j^n\cup\Gamma_{j+1}^n)\bigr)^{p/2}
  \le C_p\Theta_p(\Gamma,z_0).
\]
Assuming (i), Theorem~\ref{thm:main} provides a bound for the term on the right hand side that is independent of $z_0$. From this we conclude (ii).
It is clear that (ii) implies (iii).

Assume (iii) is true.
We construct two translated dyadic families similarly to the $1/3$-trick in \cite[Section~4]{BishopAnnals}.
For $\sigma\in\{0,\frac13\}$ and $m\ge1$, let
\[
  \mathcal D_m^\sigma
  \coloneqq \left\{
    \sigma+[j2^{-m},(j+1)2^{-m}]\colon 0\le j<2^m
  \right\},
\]
with intervals modulo $1$.
The dyadic arcs of generation $m$ based at $\gamma(\sigma)$ are the images of these intervals under $\gamma$.

Let $K_j^n=I_j^n\cup I_{j+1}^n$ with base point $\gamma(0)$ for $n\ge3$, and let $m=n-2$ and $L=2^{-m}$.
If $K_j^n$ is not contained in an interval in $\mathcal D_m^0$, then the midpoint of $K_j^n$ is an endpoint of one of the intervals in $\mathcal D_m^0$ because the endpoints of $K_j^n$ lie in a grid of step size $L/4$, and $|K_j^n|=L/2$.
Endpoints of the intervals in $\mathcal D_m^{1/3}$ and $\mathcal D_m^0$ are separated by at least $L/3$, as the fractional part of $2^m/3$ is either $1/3$ or $2/3$.
As $L/3>L/4$, there are no endpoints of the intervals in $\mathcal D_m^{1/3}$ in $K_j^n$ in this case.
Thus, in either case, $K_j^n$ is contained in an interval $J\in\mathcal D_m^\sigma$ for some $\sigma\in\{0,\frac13\}$.
Monotonicity implies
\[
  2^n\Delta(\gamma(K_j^n))
  \le 2^n\Delta(\gamma(J))
  =4\cdot 2^m\Delta(\gamma(J)).
\]
For every $K_j^n$, select one such $J$.
An interval $J$ of length $4\cdot2^{-n}$ can contain at most three of the intervals $K_j^n$, as they have length $2\cdot2^{-n}$ and their left endpoints are separated by $2^{-n}$.
Now raise both sides to the power $p/2$ and sum over $n\ge3$ and $j$ to obtain
\[
  \sum_{n\ge3}\sum_j
    \bigl(2^n\Delta(\gamma(K_j^n))\bigr)^{p/2}
  \le 3\cdot 4^{p/2}
    \sum_{\sigma\in\{0,\frac13\}}
      \mathcal E_p(\Gamma,\gamma(\sigma))
  <\infty.
\]
The terms corresponding to $n=1,2$ also have a finite sum.
Using Theorem~\ref{thm:excess}, we find $\Theta_p(\Gamma,\gamma(0))<\infty$, and using Theorem~\ref{thm:main} we conclude (i).
Using Theorems~\ref{thm:main} and~\ref{thm:pwp}, (i) is equivalent to (iv).
\end{proof}

\begin{remark}
The two-sided excess-length estimate in Theorem~\ref{thm:excess} and the equivalence of (i)--(iii) in Corollary~\ref{cor:general-p} hold for any rectifiable Jordan curve in $\mathbb R^d$, $d\ge2$, with constants which depend only on $p$.
\end{remark}

\begin{remark}
For a fixed base point, $\mathcal E_p(\Gamma,z_0)<\infty$ does not imply that $\tau\in B_p(\mathbb T)$.
In the example of the square with base point on a vertex in Section~\ref{sec:angles}, any dyadic arc of generation $n \ge 2$ is a line segment.
Thus $\Delta(\Gamma_j^n)=0$ for these generations, and $\mathcal E_p(\Gamma,z_0)<\infty$ for all $1<p<\infty$.
The corner angles are still $\pi / 2$ for all generations $n\ge2$, and so $\Theta_p(\Gamma, z_0) = \infty$.
For any corner, the union of the two dyadic arcs incident to the corner has positive excess length, although each of the dyadic arcs itself has zero excess length.
Thus, the sum over adjacent pairs in Theorem~\ref{thm:excess} is able to identify corners that the single dyadic arc sums do not.
As a consequence, in Theorem~\ref{thm:excess}, only one base point is required.
\end{remark}

\subsection{Discrete curvature}\label{sec:curvature}

\begin{theorem}\label{thm:curvature}
Let $1<p<\infty$, and let $\Gamma\subset\mathbb C$ be a rectifiable Jordan curve of length $1$.
The following conditions are equivalent.
\renewcommand{\labelenumi}{\makebox[2em][c]{\textup{(\roman{enumi})}}}
\begin{enumerate}
\item $\tau\in W^{1,p}(\mathbb T)$.
\item $\liminf_{n\to\infty}2^{n(p-1)}\sum_j\theta(n,j)^p<\infty$ for some $z_0\in\Gamma$.
\item $\sup_{z_0\in\Gamma}\sup_{n\ge1}2^{n(p-1)}\sum_j\theta(n,j)^p<\infty$.
\end{enumerate}
When these conditions hold,
\begin{equation}\label{eq:curvature-limit}
\lim_{n\to\infty}2^{n(p-1)}\sum_j\theta(n,j)^p=\int_{\mathbb T}|\tau'(s)|^p\,ds
\end{equation}
uniformly in $z_0\in\Gamma$, and $2^{n(p-1)}\sum_j\theta(n,j)^p\le(4\pi)^p\int_{\mathbb T}|\tau'|^p$ for all $n$ and $z_0$.
\end{theorem}

\begin{proof}
Let $A_n\coloneqq\sum_j\theta(n,j)^p$. In \eqref{eq:angle} we proved that for any $z_0$, $\sum_j|u^n_{j+1}-u^n_j|^p \le A_n$.
Let $U_n$ be the continuous, piecewise linear function on each dyadic interval such that $U_n(j2^{-n})=u^n_j$.
Then
\begin{align}\label{eq:Lp-estimate}
\|U_n-u_n\|_{L^p}^p&=\sum_j\int_{I_j^n}|U_n(s)-u_n(s)|^p\,ds
=\sum_j\int_0^1 t^p|u_{j+1}^n-u_j^n|^p2^{-n}\,dt\\
&=\frac{2^{-n}}{p+1}\sum_j|u_{j+1}^n-u_j^n|^p
\le \frac{2^{-n}}{p+1}\,A_n,\notag
\end{align}
where $u_n$ is the step function defined above.
Moreover,
\begin{equation}\label{eq:Wp-estimate}
\int_{\mathbb T}|U_n'|^p=\sum_j\int_{I_j^n}(2^n|u_{j+1}^n-u_j^n|)^p
=2^{n(p-1)}\sum_j|u^n_{j+1}-u^n_j|^p\le2^{n(p-1)}A_n.
\end{equation}

Assume first (ii) and fix a base point satisfying (ii).
Choose a subsequence of indices $(n_k)$ so that the sequence $2^{n_k(p-1)}A_{n_k}$ converges to its lower limit.
By \eqref{eq:Lp-estimate}, $\|U_{n_k}-u_{n_k}\|_{L^p} \to 0$.
Then the sequence $u_{n_k}$ converges to $\tau$ in $L^p(\mathbb T)$ and so does $U_{n_k}$.
Note that $|U_n|\le1$ for all $n$, and thus by \eqref{eq:Wp-estimate}, $(U_{n_k})$ is bounded in the Sobolev space $W^{1,p}(\mathbb T)$ with the norm $\|U\|_{L^p}+\|U'\|_{L^p}$.
Since $W^{1,p}(\mathbb T)$ is reflexive for $1<p<\infty$, there exists a subsequence of $U_{n_k}$ which converges weakly to $\tau$ in $W^{1,p}(\mathbb T)$.
Therefore $\tau\in W^{1,p}(\mathbb T)$.
This shows (i).

Now assume that $\tau\in W^{1,p}(\mathbb T)$.
Since the Sobolev space $W^{1,p}(\mathbb T)$ is continuously embedded in $C(\mathbb T)$, $\tau$ is continuous.
The continuous representative satisfies $|\tau|=1$ everywhere.
For $h=2^{-n}$, set
\[
\Delta_h\tau(s)\coloneqq\frac{\tau(s+h)-\tau(s)}{h},\qquad
\delta_hv_n(s)\coloneqq\frac{\tau_{I^n_{j+1}}-\tau_{I^n_j}}{h}\quad(s\in I^n_j).
\]
Then $\delta_hv_n=E_n\Delta_h\tau$, where $E_n$ denotes averaging over the intervals $I^n_j$.
Since $\Delta_h\tau\to\tau'$ in $L^p(\mathbb T)$ as $n \to \infty$,
\[
\begin{aligned}
\|\delta_hv_n-\tau'\|_{L^p}
&\leq \|E_n\Delta_h\tau-E_n\tau'\|_{L^p}+\|E_n\tau'-\tau'\|_{L^p}\\
&\le
\|\Delta_h\tau-\tau'\|_{L^p}
+
\|E_n\tau'-\tau'\|_{L^p}
\to 0
\end{aligned}
\]
due to the contraction property of $E_n$ and \eqref{eq:average}.
This proves that $\delta_hv_n\to\tau'$ in $L^p(\mathbb T)$, uniformly in $z_0$.

Let $\omega(h)\coloneqq\sup_{|s-t|\le h}|\tau(s)-\tau(t)|$.
For $s\in I=I_j^n$, since $|\tau(s)|=1$,
\[
1-|\tau_I|\le1-\langle\tau_I,\tau(s)\rangle=\frac12\fint_I|\tau(t)-\tau(s)|^2\,dt\le\frac{\omega(h)}{2}\int_I|\tau'(t)|\,dt.
\]
Since $|u_n-v_n|=1-|v_n|$, using the contraction of $E_n$ and $\omega(h)\to0$, we obtain
\[
\frac{\|u_n-v_n\|_{L^p}}{h}
\le\frac{\omega(h)}{2}\|E_n(|\tau'|)\|_{L^p}
\le\frac{\omega(h)}{2}\|\tau'\|_{L^p}
\to0
\]
uniformly in $z_0$.
Since $U_n'=(u_n(\cdot+h)-u_n)/h$ almost everywhere,
\[
\|U_n'-\tau'\|_{L^p}
\le\frac2h\|u_n-v_n\|_{L^p}
+\|\delta_hv_n-\tau'\|_{L^p}
\to0
\]
uniformly in $z_0$.
This implies
\[
2^{n(p-1)}\sum_j|u^n_{j+1}-u^n_j|^p \to \int_{\mathbb T}|\tau'|^p.
\]
By Lemma~\ref{lem:averages}, $\theta(n,j+1)\le2\pi\omega(2h)$, which goes to zero uniformly in $j$ and $z_0$.
As follows from \eqref{eq:arcsin}, the ratio of $\theta(n,j+1)$ to $|u^n_{j+1}-u^n_j|$ tends to $1$ uniformly as $n \to \infty$. This ratio is taken to be $1$ when the denominator is $0$.
So \eqref{eq:curvature-limit} follows.

By Lemma~\ref{lem:averages} and H\"older's inequality we obtain the following bounds for each generation:
\begin{align*}
\theta(n,j+1)^p&\le(2\pi)^p\fint_{I^n_j}\fint_{I^n_{j+1}}|\tau(t)-\tau(s)|^p\,dt\,ds\\
&\le (2\pi)^p\fint_{I^n_j}\fint_{I^n_{j+1}}\left(|K_j^n|^{p-1}
\int_{K_j^n}|\tau'(r)|^p\,dr
\right)\,dt\,ds\\
&\le(2\pi)^p\,2^{(1-n)(p-1)}\int_{K^n_j}|\tau'|^p.
\end{align*}
Almost all points in $\mathbb T$ are contained in two of the intervals $K^n_j$, counting multiplicity for $n=1$.
Thus summing over $j$ gives the claimed bound.
Therefore (i) implies (iii).
That (iii) implies (ii) is obvious.
\end{proof}

\begin{remark}
Theorem~\ref{thm:curvature} is also valid for rectifiable Jordan curves in $\mathbb R^d$, $d\ge2$, with the same bounds and uniformity in the base point.
\end{remark}

\subsection{The sharp lower bound}
Let the sides of the polygon $\Gamma_n$ be the vectors $z^n_{j+1}-z^n_j$, and let its turning angles be $\theta(n,j)$.
We employ the discrete form of Fenchel's theorem (see \cite[Theorem~3.4]{Milnor} and \cite[Theorem~2.4]{Sullivan}).

\begin{lemma}\label{lem:fenchel}
Let $w_0,\dots,w_{m-1}\in\mathbb C$, $m\ge2$, be nonzero vectors with $\sum_jw_j=0$.
Let $\theta_j\in[0,\pi]$ be the angle between $w_j$ and $w_{j+1}$, indices modulo $m$.
Then $\sum_j\theta_j\ge2\pi$.
\end{lemma}
Using Lemma~\ref{lem:fenchel}, Theorem~\ref{thm:curvature} and H\"older's inequality, we can find a lower bound for the sum of exterior angles of any generation and show the rigidity of circles.

\begin{theorem}\label{thm:rigidity}
Let $1<p<\infty$, and let $\Gamma\subset\mathbb C$ be a rectifiable Jordan curve of length $1$.
For all $z_0\in\Gamma$ and all $n\ge1$,
\begin{equation}\label{eq:level-lower}
\sum_j\theta(n,j)^p\ge(2\pi)^p\,2^{-n(p-1)},
\end{equation}
which implies $\Theta_p(\Gamma,z_0)\ge(2\pi)^p(2^{p-1}-1)^{-1}$.
If $\Gamma$ is a circle, then equality holds in \eqref{eq:level-lower} for each $n$.
On the other hand, if
\[
\liminf_{n\to\infty}2^{n(p-1)}\sum_j\theta(n,j)^p=(2\pi)^p
\]
for some $z_0\in\Gamma$, then $\Gamma$ is a circle.
In particular, $\Theta_p(\Gamma,z_0)=(2\pi)^p(2^{p-1}-1)^{-1}$ if and only if $\Gamma$ is a circle.
\end{theorem}

\begin{proof}
By applying Lemma~\ref{lem:fenchel} to the sides of $\Gamma_n$, and then applying H\"older's inequality to the $2^n$ angles, we obtain:
\[
2\pi\le\sum_j\theta(n,j)\le2^{n(1-1/p)}\Bigl(\sum_j\theta(n,j)^p\Bigr)^{1/p},
\]
which proves \eqref{eq:level-lower}.
If $\Gamma$ is a circle of length $1$, then adjacent sides of $\Gamma_n$ are rotated through the angle $2\pi\,2^{-n}$.
So equality holds for all $n$.

Assume the lower limit is $(2\pi)^p$.
Applying Theorem~\ref{thm:curvature} then gives $\tau\in W^{1,p}(\mathbb T)$ and $\int_{\mathbb T}|\tau'|^p=(2\pi)^p$.
Since $\tau\in W^{1,p}(\mathbb T)$ and $|\tau|=1$, we can write $\tau(s)=e^{i\beta(s)}$ on $[0,1]$ for some absolutely continuous real-valued function $\beta$.
Then we have $|\tau'|=|\beta'|$ almost everywhere.
Since $\gamma$ is then a regular $C^1$ parametrization of a Jordan curve, by the theorem of turning tangents, the rotation index of $\Gamma$ is $\pm1$, meaning $\beta(1)-\beta(0)=\pm2\pi$.
From H\"older's inequality we get
\[
(2\pi)^p=\Bigl|\int_0^1\beta'(s)\,ds\Bigr|^p\le\Bigl(\int_0^1|\beta'(s)|\,ds\Bigr)^p\le\int_0^1|\beta'(s)|^p\,ds=(2\pi)^p.
\]
The first inequality becomes an equality if and only if $\beta'$ has constant sign almost everywhere.
The second inequality becomes an equality if and only if $|\beta'|=2\pi$ almost everywhere.
In this case we have $\beta(s)=\beta(0)\pm 2\pi s$.
The curve turns with constant speed and $\Gamma$ is a circle.

If $\Theta_p(\Gamma,z_0)=(2\pi)^p(2^{p-1}-1)^{-1}$, we have equality in \eqref{eq:level-lower} for every $n$.
Thus, the lower limit must be $(2\pi)^p$ and $\Gamma$ is a circle.
\end{proof}

\begin{remark}
Lemma~\ref{lem:fenchel} and Theorem~\ref{thm:rigidity} also hold in $\mathbb R^d$ with $d\ge2$.
If the lower limit in Theorem~\ref{thm:rigidity} equals $(2\pi)^p$, then by Theorem~\ref{thm:curvature}, Fenchel's theorem, and H\"older's inequality,
\[
2\pi\le\int_{\mathbb T}|\tau'|
\le\Bigl(\int_{\mathbb T}|\tau'|^p\Bigr)^{1/p}=2\pi.
\]
By equality in Fenchel's theorem \cite[Theorem~3.4]{Milnor}, $\Gamma$ is a convex curve in an affine $2$-dimensional plane.
Equality in H\"older's inequality implies that its curvature is constant, and hence $\Gamma$ is a circle.
Proposition~\ref{prop:endpoint} below also holds in $\mathbb R^d$ with $d\ge2$.
\end{remark}

\begin{remark}
When $p=2$, the sum of the squares of the turning angles of the curves of generation $n$, $\Gamma_n$, gives a measure of the deviation of these curves from a circle.
The sum of the angles is $\ge2\pi$.
After expanding the square we have
\begin{align*}
\sum_j\theta(n,j)^2-(2\pi)^2\,2^{-n}
&=\sum_j\bigl(\theta(n,j)-2\pi\,2^{-n}\bigr)^2+4\pi\,2^{-n}\Bigl(\sum_j\theta(n,j)-2\pi\Bigr)\\
&\ge\sum_j\bigl(\theta(n,j)-2\pi\,2^{-n}\bigr)^2.
\end{align*}
Summing over $n\ge1$ and using $\sum_{n\ge1}2^{-n}=1$, we obtain
\[
\sum_{n\ge1}\sum_j\bigl(\theta(n,j)-2\pi\,2^{-n}\bigr)^2\le\Theta_2(\Gamma,z_0)-(2\pi)^2.
\]
\end{remark}
By Lemma~\ref{lem:fenchel}, for any rectifiable Jordan curve, $\Theta_p(\Gamma,z_0)$ is infinite, for any $0<p\le1$.

\begin{proposition}\label{prop:endpoint}
Let $0<p\le1$.
Then, for any rectifiable Jordan curve $\Gamma$ and $z_0\in\Gamma$, for all $n\ge1$, $\sum_j\theta(n,j)^p\ge2\pi^p$.
In particular $\Theta_p(\Gamma,z_0)=\infty$.
\end{proposition}

\begin{proof}
For $0\le\theta\le\pi$ we have $\theta^p\ge\pi^{p-1}\theta$, and from Lemma~\ref{lem:fenchel} we get
\[
\sum_j\theta(n,j)^p\ge\pi^{p-1}\sum_j\theta(n,j)\ge2\pi^p.\qedhere
\]
\end{proof}

\begin{remark}
Proposition~\ref{prop:endpoint} does not describe the curves in the $1$-integrable Teichm\"uller space, the description of which can be found in \cite{MatsuzakiWP,MatsuzakiWeiArkiv} using a different Besov space.
For $p=1$, (ii) doesn't imply (i) in Theorem~\ref{thm:curvature}.
This is the case, for instance, of a square with a vertex at the base point. Then $\sum_j\theta(n,j)=2\pi$ for all $n$, and the unit tangent function does not belong to $W^{1,1}(\mathbb T)$, as it is not continuous.
\end{remark}

\end{document}